\documentclass[12pt,reqno]{amsart}
\usepackage{amsmath, amssymb, amsthm, enumerate, graphicx, mathtools, array, bm}
\usepackage[backend=biber, style=alphabetic, doi=false, isbn=false, url=false, eprint=false]{biblatex}
\usepackage[margin=1in]{geometry} 
\usepackage{hyperref}

\newtheorem{theorem}{Theorem}
\newtheorem{lemma}[theorem]{Lemma}
\newtheorem{corollary}[theorem]{Corollary}
\newtheorem{proposition}[theorem]{Proposition}
\theoremstyle{definition}

\newtheorem*{remark*}{Remark}
\newcommand{\Z}{\mathbb{Z}}

\newcommand{\Q}{\mathbb{Q}}

\newcommand{\pfrac}[2]{\left(\frac{#1}{#2}\right)}

\mathtoolsset{showonlyrefs}

\title{Explicit nonvanishing of Poincar\'{e} series}
\date{\today}
\author{Nickolas Andersen}
\author{Ethan Donahey}
\author{Diana Ellingford}
\begin{document}

\begin{abstract}
    We investigate the vanishing of Poincar\'{e} series for congruence subgroups, building on recent work of Kimmel. 
    For each level $N$, we give explicit bounds on the weight $k$ and index $m$, dependent on $N$ (with stronger results for squarefree $N$), for which the Poincar\'e series $P_{k,m,N}$ does not vanish identically. 
\end{abstract}

\maketitle

\section{Introduction}\label{sec:intro}
    Poincar\'e series are among the most natural constructions in the theory of modular forms.
    The family of Poincar\'e series of a given weight and level provides an explicit spanning set for the space of cusp forms. 
    However, in contrast with the Eisenstein series whose coefficients are explicit twisted divisor sums, determining when an individual Poincar\'e series vanishes is a surprisingly subtle problem.
    A particularly striking example of this occurs in weight $12$ and level $1$, where the nonvanishing of the $m$-th Poincar\'e series is equivalent to the nonvanishing of the value $\tau(m)$ of Ramanujan's tau function.
    Thus, Lehmer's conjecture is equivalent to the nonvanishing of an entire family of Poincar\'e series.
    
    For $N\geq 1$, let $\Gamma_0(N)$ denote the congruence subgroup 
    \[
        \Gamma_0(N)=\left\{\begin{pmatrix}a & b \\c & d\end{pmatrix}\in\operatorname{SL}_2(\Z):N\vert c\right\},
    \] 
    and let $\Gamma_\infty = \langle \pm (\begin{smallmatrix}1 & 1 \\ 0 & 1\end{smallmatrix})\rangle$ denote the stabilizer of the cusp $\infty$.
    Let $k\geq 4$ be even and let $m\geq 1$.
    The Poincar\'{e} series $P_{k,m,N}$ of weight $k$, index $m$, and level $N$ at the cusp $i\infty$ is given by 
    \[P_{k,m,N}(z)=\sum_{\gamma\in\Gamma_\infty\backslash\Gamma_0(N)}(cz+d)^{-k}e(m\gamma z),
    \] 
    where $e(z)=\exp(2\pi iz)$, 
    $\gamma=\left(\begin{smallmatrix} a & b \\ c & d\end{smallmatrix}\right)$ and $\gamma z = \frac{az+b}{cz+d}$.
    
    The set $\{P_{k,m,N} : m\geq 1\}$ spans the space $S_k(N)$ of cusp forms of weight $k$ for $\Gamma_0(N)$. 
    That space is finite dimensional, so there is a vast system of linear dependencies among the Poincar\'{e} series. 
    Despite that, for level $1$ it is conjectured that $P_{k,m,1} \neq 0$ unless $k\in \{4,6,8,10,14\}$, where vanishing is forced by $S_k(1) = \{0\}$.
    While this remains an open question, partial results are known. 
    The first progress was achieved by Rankin \cite{rankin}, who showed that when $k$ is sufficiently large and $m$ satisfies 
    \[1\le m\le k^2\exp\left(-\frac{B\ln k}{\ln\ln k}\right)\] 
    for a suitable positive constant $B$, then $P_{k,m,1} \neq 0$.
    Rankin's theorem was recently improved by Kimmel \cite{kimmel}, who enlarged the $m$-range to 
    \begin{equation} \label{eq:m-range-level-1}
        1\le m\le \frac{(k-1)^2}{16\pi^2}
    \end{equation}
    for all sufficiently large $k$. 
    Our first theorem makes ``sufficiently large'' explicit in Kimmel's result.
    This result also essentially appears in Section~5 of \cite{jenkins-rouse}.
    
    \begin{theorem} \label{thm:1}
        For every even integer $k \geq 16$ and each $1\le m \le \frac{(k-1)^2}{16\pi^2}$, we have $P_{k,m,1}\neq 0.$
    \end{theorem}

    \begin{remark*}
        Since $(12-1)^2 < 16\pi^2$, the interval \eqref{eq:m-range-level-1} is empty when $k=12$, so Theorem~\ref{thm:1} does not say anything about nonvanishing of Poincar\'e series in that case.
        There are no nonzero cusp forms in weights $k=2, 4, 6, 8, 10,$ and $14$ when $N=1$.
    \end{remark*}
    
    For higher levels, Rankin's result was extended by Mozzochi \cite{mozzochi} to groups of any level $N\ge 1$ and a weaker result was given by Lehner \cite{lehner} for arbitrary Fuchsian groups. For arbitrary $N$, the result by Mozzochi still gives the largest interval for $m$. 
    However, when $N$ is squarefree, Kimmel \cite{kimmel} showed that $P_{k,m,N} \neq 0$ when 
    \[
        1 \le m \le \frac{(k-1)^2N^2}{16\pi^2},
    \] 
    for all sufficiently large $k$ (where ``sufficiently large'' depends on $N$). 
    Our next theorem provides a nonvanishing result for an explicit set of weights and indices depending on $N$. 
    It requires the somewhat complicated arithmetic function
    \begin{equation} \label{eq:g-N-def}
        g(N) = \prod_{\substack{p\mid N \\ p\geq 11}} \pfrac{p^2-1}{p-3}^{\frac{p-3}{4}} \times 
        \begin{cases}
            \frac 12(3+\sqrt 5) & \text{ if } 5\mid N, \\
            1 & \text{ otherwise}.
        \end{cases}
    \end{equation}

    \begin{theorem}\label{thm:not1}
        Suppose that $N\geq 2$ is squarefree.
         Then for all $k,m$ satisfying
        \begin{equation} \label{eq:thm-k-m-bounds}
            k > \frac{\log(\tfrac 94 Ng(N))}{\log 4 - 1} \quad \text{ and } \quad 1\le m \le \frac{(k-1)^2N^2}{16\pi^2}
        \end{equation}
        we have $P_{k,m,N}\neq0$.
    \end{theorem}

\begin{figure}[ht]
        \centering
        \includegraphics[width=0.5\linewidth]{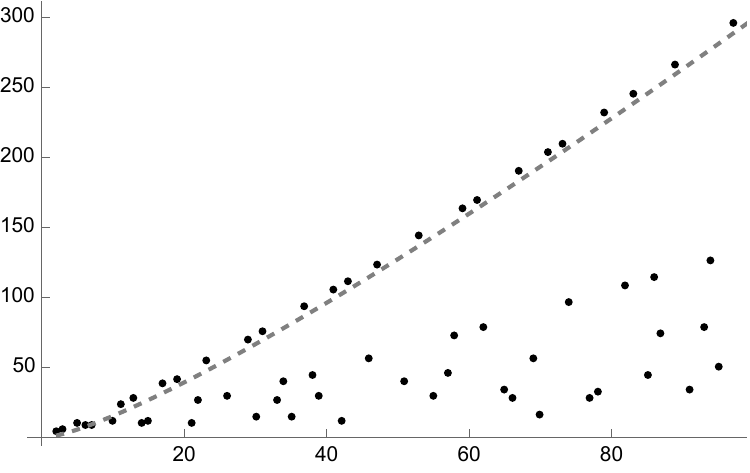}
        \caption{Smallest even integer $k$ (vertical axis) satisfying the bound in \eqref{eq:thm-k-m-bounds} for squarefree $N\geq 2$ (horizontal axis), together with the curve $k=.65N\log N$ (dashed), the approximate order of growth when $N$ is prime.}
        \label{fig:knplot}
    \end{figure}

    Figure~\ref{fig:knplot} shows the $(N,k)$ points satisfying \eqref{eq:thm-k-m-bounds} for squarefree $2\leq N \leq 100$.

    In some cases we can do better when we know information about the common divisors of $m$ and $N$.
    The next result deals with the most extreme case when $m$ is a multiple of $N$.

   \begin{theorem} \label{thm:Ndivm}
        Suppose that $N\geq 2$ is squarefree and that $k\geq 4$. Then $P_{k,m,N} \neq 0$ for every $m$ satisfying
        \begin{equation} \label{eq:m-bound-thm4}
            1 \leq m \leq \frac{(k-1)^2N^2}{16\pi^2} \quad \text{ and } \quad N\mid m.
        \end{equation}
    \end{theorem}

    For each of the theorems above, the proof actually shows that the first coefficient of $P_{k,m,N}$ does not vanish, i.e.~the order of vanishing of $P_{k,m,N}$ is exactly one.
    If we look instead at all of the coefficients of index $1\leq n \leq 2N$, we can prove that at least one of them does not vanish, at the cost of contracting the $m$-interval by a factor of $2N$.
    Kimmel's Theorem~2.5 \cite{kimmel} shows that $P_{k,m,N} \neq 0$ for every $m$ satisfying 
    \[
    (m,N)=1 \quad \text{ and } \quad 1\leq m \leq \frac{(k-1)^2N}{32\pi^2}
    \]
    and for $k \gg \omega(N)$ (the number of primes dividing $N$) when $N$ is squarefree.
    The following theorem improves this result by removing the squarefreeness condition and the gcd condition and by making the lower bound for $k$ an explicit constant.

    \begin{theorem} \label{thm4}
        Suppose that $N\geq 2$ and that $k\geq 4$. Then $P_{k,m,N} \neq 0$ for every $m$ satisfying
        \begin{equation} \label{eq:thm4-m-ineq}
            1 \leq m \leq \frac{(k-1)^2N}{32\pi^2}.
        \end{equation}
    \end{theorem}

    As in \cite{kimmel}, the heart of these results is an explicit lower bound for Kloosterman sums (see Proposition~\ref{prop:kloo-p-lower} and Corollary~\ref{cor:ep-N-lower}).
    The Kloosterman sum is
    \[
        K(a,b,c) = \sum_{\substack{d\bmod c \\ (c,d) = 1}} e\pfrac{a\bar d + bd}{c},
    \]
    where $d\bar d\equiv 1\pmod c$.
    Trivially, we have $|K(a,b,c)| \leq c$, and the Weil bound gives
    \begin{equation} \label{eq:weil}
        |K(a,b,c)| \leq \sigma_0(c) (a,b,c)^{\frac 12} c^{\frac 12},
    \end{equation}
    where $\sigma_0(c)$ is the number of divisors of $c$.
    Upper bounds for averages of $K(a,b,c)$ for $c$ in some range are important for solving many problems in analytic number theory (see, for example, \cite{michel} and the references therein). 
    This area is sometimes called ``Kloostermania.''
    By contrast, lower bounds for Kloosterman sums have not received as much attention. 
    The paper \cite{baier} gives an explicit lower bound for Kloosterman sums in the cases in which the sums do not vanish (see also Section~3 of \cite{kimmel}).
    Here we prove new lower bounds for the sums $K(a,b,c)$ when $c$ is squarefree; see Proposition~\ref{prop:kloo-p-lower} and Corollary~\ref{cor:ep-N-lower}.
    Somewhat surprisingly, we do not use the Weil bound \eqref{eq:weil} in any of our arguments.
    
    The remaining ingredients in the proofs of the main theorems are primarily explicit versions of results of \cite{kimmel}. 
    That paper gives a simple method for proving nonvanishing of $P_{k,m,N}$ which we outline here. 
    The $n$-th Fourier coefficient $p_{k,N}(m,n)$ of $P_{k,m,N}$ is given by 
    \begin{equation} \label{eq:coeff-formula}
    p_{k,N}(m,n) = \delta_{m,n}+2\pi i^k\left(\frac{n}{m}\right)^{\frac{k-1}{2}}\sum_{c\ge 1}\frac{K(m,n,cN)}{cN}J_{k-1}\left(\frac{4\pi\sqrt{mn}}{cN}\right),
    \end{equation}
    where $\delta_{m,n}$ is the Kronecker delta function, and $J_{k-1}$ is the Bessel function of the first kind. 
    To show that $P_{k,m,N}\neq 0$, it suffices to show that any of the Fourier coefficients of $P_{k,m,N}$ is nonzero. 
    In the proofs of the first three theorems, we do this with the coefficient of index $n=1$. 
    To deal with the Kronecker delta function, we split into cases $m=1$ and $m>1$.
    When $m=1$, $\delta_{m,1}=1$ and it is enough to demonstrate that the absolute value of the infinite sum in \eqref{eq:coeff-formula} is less than $\frac{1}{2\pi}$. This is achieved with upper bounds on the Kloosterman sum and sums of the $J$-Bessel function. When $m>1$, $\delta_{m,1}=0$ and the strategy employed is to show that the first term in the sum is larger than the absolute value of the rest of the sum. This is accomplished by an explicit lower bound on the Kloosterman sum and $J$-Bessel function adapted from the work of \cite{miller} in combination with upper bounds similar to the $m=1$ case. In Section \ref{sec:lemmas}, the explicit bounds on the relevant functions are proved, while the Theorems are proved in Section \ref{sec:proof}. 

\section{Explicit estimates for Kloosterman sums and the J-Bessel function}\label{sec:lemmas}

Basic properties of Kloosterman sums can be found in \cite[Chapter~4]{iwaniec}.
In \cite[Section~2]{baier} it is shown that $K(m,1,N) \neq 0$ whenever $N$ is squarefree, and Proposition~1 of that paper gives a lower bound for $|K(m,1,N)|$ in that case.
We begin this section by proving a slightly stronger lower bound for $|K(m,1,N)|$ by computing second moments.
The first result is elementary.

\begin{lemma} \label{lem:kloo-second-moment} For any $c\geq 1$ we have
    \begin{equation}
        \sum_{\substack{a\bmod c}} |K(a,b,c)|^2 = c \varphi(c),
    \end{equation}
    where $\varphi$ denotes Euler's totient function.
\end{lemma}

\begin{proof}
    Opening the Kloosterman sums and swapping the order of summation, we get
    \[
        \sum_{\substack{a\bmod c \\ (a,c)=1}} |K(a,b,c)|^2 = \sum_{\substack{x\bmod c \\ (x,c)=1}} \sum_{\substack{y\bmod c \\ (y,c)=1}} e\pfrac{x-y}{c} \sum_{a\bmod c} e\pfrac{a(\bar x - \bar y)}{c}.
    \]
    The inner sum equals zero unless $x\equiv y\pmod{c}$, in which case it equals $c$.
    The remaining sums collapse to one sum of length $\varphi(c)$, with summands equal to $1$.
\end{proof}

For the next result we restrict to prime $c$ and $n=1$. For notational convenience, set
\[
    K_c(m) = K(m,1,c).
\]

\begin{lemma} \label{lem:kloo-moments}
    Suppose that $p\geq 5$ is prime. 
    If $(\frac {\cdot}p)$ denotes the Legendre symbol then
    \begin{equation}
        \sum_{a=0}^{p-1} \pfrac ap |K_p(a)|^2 = -p.
    \end{equation}
\end{lemma}

\begin{proof}
    We use the quadratic Gauss sum
    \[
        G(x,p) = \sum_{a=0}^{p-1} \pfrac ap e\pfrac{ax}{p} = \pfrac xp G(p),
    \]
    where $G(p) = G(1,p)$ and $G(p)^2 = (\frac {-1}p) p$.
    Opening the Kloosterman sums and swapping the order of summation, we obtain
    \[
        \sum_{a=0}^{p-1} \pfrac ap |K_p(a)|^2 = \sum_{x=1}^{p-1}\sum_{y=1}^{p-1} e\pfrac{x-y}{p} G(\bar x - \bar y,p) = G(p)\sum_{x=1}^{p-1}\sum_{y=1}^{p-1} \pfrac{\bar x - \bar y}{p} e\pfrac{x-y}{p}.
    \]
    We make the change of variable $x=yt$. Then the double sum above equals
    \[
        G(p) \sum_{t=1}^{p-1} \pfrac{\bar t-1}{p} \sum_{y=1}^{p-1} \pfrac yp e\pfrac{y(t-1)}{p} = G(p)^2 \sum_{t=2}^{p-1} \pfrac{-t}p
    \]
    because the $t=1$ term evaluates to zero.
    This last expression equals $ -(\frac {-1}p) G(p)^2 = -p$.
\end{proof}

A modification of the argument of \cite{baier} yields a lower bound for $K_p(m)$.

\begin{proposition} \label{prop:kloo-p-lower}
    If $p\geq 5$ is prime then
    \[
        |K_p(m)| \geq \pfrac{p^2-1}{p-3}^{-\frac{p-3}{4}}.
    \]
\end{proposition}

\begin{proof}
    If $m=0$ then $K_p(m) = -1$, so for the remainder of the proof we may assume that $1\leq m \leq p-1$.
    The sum $K_p(m)$ is a nonzero real algebraic integer in the field $\Q(\zeta_p+\zeta_p^{-1})$, so its norm $\mathcal N(K_p(m))$ is a rational integer.
    Let $\sigma_a$ denote the automorphism sending $\zeta_p$ to $\zeta_p^a$; then $\sigma_a(K_p(m)) = K_p(a^2m)$.
    It follows that $1 \leq |\mathcal N(K_p(m))| = \prod_{t\in H} |K_p(tm)|$,
    where $H = (\mathbb F_p^\times)^2$.
    Therefore
    \[
        1 \leq |K_p(m)|^2 \prod_{\substack{t\in H \\ t\neq 1}} |K_p(tm)|^2.
    \]
    The number of terms in this product is $r=\frac{p-3}{2}$.
    Thus, the AM--GM inequality yields
    \[
        \prod_{\substack{t\in H \\ t\neq 1}} |K_p(tm)|^2 \leq \left(\frac 1r \sum_{\substack{t\in H}} |K_p(tm)|^2 \right)^r,
    \]
    where we have used positivity to drop the condition $t\neq 1$.
    As $t$ runs over $H$, the quantity $tm$ stays in the set of quadratic residues or the set of quadratic nonresidues, depending on the value of $(\frac mp)$.
    By Lemmas~\ref{lem:kloo-second-moment} and \ref{lem:kloo-moments} we have
    \[
        \sum_{(\frac ap) = 1} |K_p(a)|^2 + \delta \sum_{(\frac ap) = -1} |K_p(a)|^2 = 
        \begin{cases}
            p^2 - p - 1 & \text{ if } \delta = 1, \\
            -p & \text{ if } \delta = -1.
        \end{cases}
    \]
    Adding or subtracting these two equations, we find that
    \[
        2\sum_{(\frac ap) = 1} |K_p(a)|^2 = p^2-2p-1 \quad \text{ and } \quad 2\sum_{(\frac ap) = -1} |K_p(a)|^2 = p^2-1.
    \]
    In either case, for $\delta=\pm 1$, we have
    \[
        \sum_{(\frac ap) = \delta} |K_p(a)|^2 \leq \frac{p^2-1}{2}.
    \]
    It follows that
    \[
        1 \leq |K_p(m)|^2 \left(\frac{p^2-1}{p-3}\right)^{\frac{p-3}2},
    \]
    and this completes the proof.
\end{proof}

The previous proposition allows us to obtain a uniform lower bound for $|K(m,1,N)|$ when $N$ is squarefree.
Following \cite{kimmel}, define
\begin{equation} \label{eq:epN-def}
    \epsilon_N = \min_{m\bmod N} |K(m,1,N)|.
\end{equation}
Table~\ref{tab:ep-p} gives approximate values of $\epsilon_p$ for small primes $p$.

\begin{corollary} \label{cor:ep-N-lower}
    If $N$ is squarefree
    then
    \[
        \epsilon_N \geq \prod_{\substack{p\mid N \\ p\geq 11}} \pfrac{p^2-1}{p-3}^{-\frac{p-3}{4}} \times 
        \begin{cases}
            \frac{3-\sqrt 5}{2} & \text{ if }5\mid N, \\
            1 & \text{ if } 5\nmid N.
        \end{cases}
    \]
\end{corollary}

\begin{proof}
    For each $p\mid N$, let $N_p = N/p$ and let $u_p = \overline N_p$ denote the inverse of $N_p$ modulo $p$.
    Then
    \[
        K(m,1,N) = \prod_{p\mid N} K(mu_p^2,1,p).
    \]
    By the Chinese Remainder Theorem, the map $m\mapsto (mu_p^2)_{p\mid N}$ from $\Z/N\Z$ to $\prod_{p\mid N} (\Z/p\Z)$ is a bijection.
    Thus, as $m$ varies modulo $N$, the quantities $mu_p^2$ vary independently modulo each prime $p\mid N$. Taking the minimum of the absolute value of the product therefore gives $\epsilon_N = \prod_{p\mid N} \epsilon_p$.
    A computation shows that $\epsilon_p = 1$ for $p=2,3,7$ and $\epsilon_5 = \frac 12(3-\sqrt 5)$. The corollary now follows from Proposition~\ref{prop:kloo-p-lower}.
\end{proof}

\begin{table}[ht]
    \centering
    \begin{tabular}{c|c|c|c|c|c|c|c|c|c|c|c|c}
        $p$ & 2 & 3 & 5 & 7 & 11 & 13 & 17 & 19 & 23 & 29 & 31 & 37 \\
        \hline
        $\epsilon_p$ & 1 & 1 & 0.382 & 1 & $0.176$ & $0.240$ & 1 & 0.698 & 0.086 & 0.165 & 0.423 & 0.035 \\
    \end{tabular}
    \vspace{1em}
    \caption{Approximate values of $\epsilon_p$ for small primes.}
    \label{tab:ep-p}
\end{table}

Our next aim is to provide a ``level-lowering'' device for the Kloosterman sums appearing in \eqref{eq:coeff-formula}.
Essentially, when $m$ and $N$ share a common factor, we can replace the level $N$ in $K(m,1,Nc)$ by $N/(m,N)$.
We begin with a simple lemma.

\begin{lemma} \label{lem:kloo-zero}
    Let $p$ be a prime. If $p\mid a$ and $p\nmid b$ then
    \[
        K(a,b,p^\alpha) = 
        \begin{cases}
            -1 & \text{ if } \alpha = 1, \\
            0 & \text{ if } \alpha \geq 2.
        \end{cases}
    \]
\end{lemma}

\begin{proof}
    In the case $\alpha=1$ we have
    \[
        K(a,b,p) = K(0,b,p) = \sum_{d=1}^{p-1} e\pfrac{db}{p} = -1.
    \]
    If $\alpha \geq 2$, the replacement $d \mapsto d+p^{\alpha-1}$ yields
    \[
        K(a,b,p^\alpha) = \sum_{\substack{d \bmod p^\alpha \\ p\nmid d}} e\pfrac{\bar d(1-\bar dp^{\alpha-1})a+(d+p^{\alpha-1})b}{p^\alpha} = e\pfrac{b}{p} K(a,b,p^\alpha),
    \]
    so $K(a,b,p^\alpha) = 0$.
\end{proof}

\begin{lemma} \label{lem:kloo-items}
    Suppose that $N$ is squarefree and let $N_m = \frac{N}{(m,N)}$.
    \begin{enumerate}
        \item If $(m,N,c)>1$ then $K(m,1,Nc)=0$.
    Otherwise, there exist units $u,u'$ modulo $N_mc$ such that
    \[
        |K(m,1,Nc)| = |K(um,u',N_m c)|.
    \]
    \item If $N\mid m$ then $|K(m,1,N)| = 1$.
    \end{enumerate}
    
\end{lemma}

\begin{proof}
    By the twisted multiplicativity of the Kloosterman sums we have
    \[
        K(m,1,Nc) = \prod_{\substack{p^\alpha \mid\mid Nc \\ p\mid (m,N)}} K(u_p m,u_p',p^\alpha) \prod_{\substack{p^\alpha \mid\mid Nc \\ p\nmid (m,N)}} K(u_p m,u_p',p^\alpha),
    \]
    where each $u_p$ and $u_p'$ is a unit modulo $p^\alpha$.
    By Lemma~\ref{lem:kloo-zero}, the first product is zero if $(m,N,c)>1$, otherwise it equals $\pm 1$. The second product recombines to $K(um,u',N_mc)$ for some units $u,u'$ modulo $N_mc$. This proves item (1).
    Now suppose that $N\mid m$. Then $N_m = 1$.
    Thus item (2) follows immediately from item (1).
\end{proof}

Now that we have upper and lower bounds on the Kloosterman sums, we will do the same for the Bessel function.
The following lemma gives a lower bound for the Bessel function, which we will use in conjunction with the lower bound for $\epsilon_N$ when finding a lower bound for the first term of the sum in $p_{k,N}(m,n)$.
\begin{lemma}\label{lem:Jlower}
    For $\nu \ge 3$ and $0 \le \delta \le 1$ we have
\begin{equation}J_\nu(\nu\delta)\ge C\nu^{-\frac{1}{3}}\delta^\nu,\qquad\text{where}\qquad C=\frac{\Gamma(\frac{1}{3})\sqrt[3]{\frac{30}{31}}}{48^\frac{1}{6}\pi}\approx0.442445.\label{eq:Jlow}\end{equation}
\end{lemma}

\begin{proof}
    We first note that for $0\le \delta \le 1$ and $\nu\ge 0$, we have \[J_\nu(\nu\delta)\ge J_\nu(\nu)\delta^\nu\] from \parencite[(10.14.7)]{dlmf}. 
    It is proven in \cite{miller} that for $\nu>0$, \[J_\nu(\nu)\ge \frac{A}{(\nu+a_0)^\frac{1}{3}}\qquad\text{for}\qquad A=\frac{\Gamma(\frac{1}{3})}{48^\frac{1}{6}\pi},\,a_0=0.0943498.\] 
    As $\nu\ge3,$ we obtain \[\frac{1}{(\nu+a_0)^\frac{1}{3}}\ge\frac{1}{(\nu+0.1)^\frac{1}{3}}\ge\frac{1}{(\frac{31}{30}\nu)^\frac{1}{3}}=\sqrt[3]{\frac{30}{31}}\nu^{-\frac{1}{3}}.\] 
    Combining these results yields \[J_\nu(\nu)\ge\frac{\Gamma(\frac{1}{3})\sqrt[3]{\frac{30}{31}}}{48^\frac{1}{6}\pi}\nu^{-\frac{1}{3}}.\] 
    This completes the proof.
\end{proof}
The next lemma is used to find upper bounds for sums of Bessel functions, which we use when bounding the tail of the sum in $p_{k,N}(m,n)$ in the $m>1$ case, and bounding the entire sum in the $m=1$ case. 
These bounds are also useful for doing explicit computations, such as those in the proof of Theorem~\ref{thm:not1}.
\begin{lemma} 
Suppose that $N\geq 1$ and let $\delta \geq 0$. Let $\nu$ be an integer.
    \begin{enumerate}
    \item If $\nu\ge2$ then 
    \begin{equation} \label{eq:Jupper1}
        \sum_{c\ge 1} \left| J_\nu\left(\nu\frac{\delta}{c}\right) \right| \le \frac{\nu^{-\frac{1}{2}}}{\sqrt{2\pi}}\left(\frac{\nu}{\nu-1}\right)\left(\frac e2 \delta\right)^\nu.
    \end{equation}
    \item If $\nu \geq 3$ then
    \begin{equation} \label{eq:Jupper2}
        \sum_{c\ge 2}\left|J_\nu\left(\nu\frac{\delta}{c}\right) \right| \le \sqrt{\frac{2}{\pi}}\nu^{-\frac{1}{2}}\left(\frac{e}{4}\delta\right)^\nu.
    \end{equation}
    \end{enumerate}
\end{lemma}
\begin{proof}
    We start by following Kimmel's argument in \cite[Lemma~3.7]{kimmel}, using Rankin's explicit bound \cite[Lemma~4.1]{rankin}: for $\nu \ge 1$ and $\delta \ge 0$, 
    \begin{equation} \label{eq:rankin-j-upper}
    |J_\nu(\nu \delta)|\le\frac{1}{\sqrt{2\pi}}\nu^{-\frac{1}{2}}\left(\frac{e}{2}\delta\right)^\nu.
    \end{equation}
    Then for any $c_0\geq 1$ we have
    \begin{align*}
    \sum_{c\ge c_0}\left|J_\nu\left(\nu\frac{\delta}{c}\right)\right| &\le \frac{\nu^{-\frac{1}{2}}}{\sqrt{2\pi}}\left(\frac{e}{2}\delta\right)^\nu\sum_{c\ge c_0}c^{-\nu} \\
    &\le \frac{\nu^{-\frac{1}{2}}}{\sqrt{2\pi}}\left(\frac{e}{2}\delta\right)^\nu\left(c_0^{-\nu}+\int_{c_0}^\infty x^{-\nu}\,dx\right),
    \end{align*}
    where the last line uses the integral test. 
    Evaluating the integral yields
    \begin{equation}\ \sum_{c\ge c_0}\left|J_\nu\left(\nu\frac{\delta}{c}\right)\right|\le\frac{\nu^{-\frac{1}{2}}}{\sqrt{2\pi}}\left(\frac{e}{2}\delta\right)^\nu c_0^{-\nu}\left(1+\frac{c_0}{\nu-1}\right).\label{eq:besselsum}\end{equation}
    Item (1) follows from setting $c_0 = 1$, and item (2) follows from setting $c_0 = 2$ and applying the bound $1+\frac 2{\nu-1} \leq 2$.
\end{proof}

\section{Proofs of Theorems}

\label{sec:proof}

The proofs of all four theorems follow the same general outline.
We begin with some preliminary results which capture the common features of the proofs.
Throughout this section we let
\[
    \nu=k-1 \quad \text{ and } \quad \delta=\frac{4\pi\sqrt{m}}{N\nu}. 
\]
Then by \eqref{eq:coeff-formula} we have
\begin{equation} \label{eq:coeff-formula-nu-delta}
    p_{k,N}(m,1) = \delta_{m,1} + 2\pi i^k m^{-\frac \nu 2} \sum_{c\ge 1}\frac{K(m,1,cN)}{cN}J_{\nu}\left( \nu \frac{\delta}{c} \right).
\end{equation}

Our first result is for the special case $m=1$.

\begin{proposition} \label{prop:ineq-1}
    If
    \[
        \sqrt{\frac{2\pi}{\nu}}\left(\frac{\nu}{\nu-1}\right)\left(\frac{2\pi e}{N\nu}\right)^\nu < 1
    \]
    then
    \[
        p_{k,N}(1,1) \neq 0.
    \]
\end{proposition}

\begin{proof}
    By \eqref{eq:coeff-formula-nu-delta} we have
    \[
        p_{k,N}(1,1) = 1 + 2\pi i^k\sum_{c\ge 1}\frac{K(1,1,cN)}{cN}J_{\nu}\left( \nu \frac{\delta}{c} \right),
    \]
    so to prove that $p_{k,N}(1,1)\neq 0$ it suffices to show that
    \[
        \left|\sum_{c\ge 1}\frac{K(1,1,cN)}{cN}J_{\nu}\left(\nu \frac{\delta}{c}\right)\right|<\frac{1}{2\pi}.
    \] 
    By \eqref{eq:Jupper1} and the trivial bound $|K(m,n,c)|\leq c$ we have
    \[
        \left|\sum_{c\ge 1}\frac{K(1,1,cN)}{cN}J_{\nu}\left(\nu \frac{\delta}{c}\right)\right| \leq \sum_{c\geq 1} \left| J_\nu\left(\nu \frac{\delta}{c}\right) \right| \leq \frac{1}{\sqrt{2\pi \nu}}\left(\frac{\nu}{\nu-1}\right)\left(\frac{2\pi e}{N\nu}\right)^\nu.
    \]
    This completes the proof of the proposition.
\end{proof}

Our next result is for $m\geq 2$.
Recall from \eqref{eq:epN-def} and Lemma~\ref{lem:kloo-items} that $\epsilon_N = \min_m|K(m,1,N)|$ and $N_m = N/(N,m)$.

\begin{proposition} \label{prop:ineq-2}
    Suppose that $N$ is squarefree and $m \geq 2$. If $\delta \leq 1$ and
    \[
        \frac{N_m}{\epsilon_N} < C\sqrt{\frac{\pi}{2}} \nu^{1/6} \pfrac{4}{e}^\nu
    \]
    then
    \[
        p_{k,N}(m,1) \neq 0.
    \]
\end{proposition}

\begin{proof}
    To prove that $p_{k,N}(m,1)\neq 0$, we will show that the $c=1$ term of the sum is larger in absolute value than the tail $c\geq 2$.
    By \eqref{eq:coeff-formula-nu-delta} we have
    \[
        \tfrac{1}{2\pi}i^{-k}m^{\frac \nu2}p_{k,N}(m,1) = \frac{K(m,1,N)}{N} J_{\nu}(\nu\delta) + \sum_{c\ge 2}\frac{K(m,1,cN)}{cN}J_{\nu}\left(\nu \frac{\delta}{c}\right).
    \]
    For the first term we use that $|K(m,1,N)| \geq \epsilon_N$.
    Then by Lemma~\ref{lem:Jlower}, a lower bound for the $c=1$ term is
    \[
        \left|\frac{K(m,1,N)}{N} J_{\nu}(\nu\delta)\right| \geq C\frac{\epsilon_N}{N} \nu^{-1/3}\delta^\nu.
    \]
    By Lemma~\ref{lem:kloo-items}, the tail of the sum satisfies
    \begin{align*}
        \sum_{c\ge 2}\frac{|K(m,1,Nc)|}{Nc}\left|J_{\nu}\left(\nu \frac{\delta}{c}\right)\right| 
        &= \sum_{\substack{c\ge 2 \\ (m,N,c)=1}}\frac{|K(um,u',N_m c)|}{Nc}\left|J_{\nu}\left(\nu \frac{\delta}{c}\right)\right| \\
        &\leq
        \frac{1}{(m,N)}\sum_{\substack{c\ge 2 \\ (m,N,c)=1}} \left|J_{\nu}\left(\nu \frac{\delta}{c}\right)\right|
    \end{align*}
    Thus it suffices to establish the inequality
    \[
        \sum_{c\geq 2} \left| J_{\nu}\left(\nu \frac{\delta}{c}\right) \right| < C\frac{\epsilon_N}{N_m} \nu^{-1/3}\delta^\nu.
    \]
    The estimate \eqref{eq:Jupper2} finishes the proof.
\end{proof}

It is now straightforward to prove Theorem~\ref{thm:1}.

\begin{proof}[Proof of Theorem~\ref{thm:1}]
Let $N=1$ and suppose that $k\geq 16$.
We begin with the case $m=1$.
The function
\[
    f(\nu) = \sqrt{\frac{2\pi}{\nu}}\left(\frac{\nu}{\nu-1}\right)\left(\frac{2\pi e}{\nu}\right)^\nu
\]
is decreasing for $\nu \geq 6$ and $f(17) < 0.7$, so by Proposition~\ref{prop:ineq-1} we have $p_{k,1}(1,1) \neq 0$ for $k\geq 18$.
For the remaining case $k=16$ we compute $p_{16,1}(1,1) = S_1 + S_2$, where
    \[
        S_1=1+2\pi J_{15}\left(4\pi\right)\quad\text{and}\quad |S_2| \leq 2\pi \sum_{c\ge 2} \left|J_\nu\left(\nu\frac{\delta}{c}\right)\right|.
    \] 
By \eqref{eq:Jupper2} we have $|S_2| \leq \frac 14$, and since $S_1>1$ this shows that $p_{16, 1}(1,1) \neq 0$.

Now suppose that $m\geq 2$.
By Proposition~\ref{prop:ineq-2}, since $\epsilon_1 = 1$ we need to establish the inequality 
\begin{equation} \label{eq:to-show-thm1}
    C \sqrt{\frac{\pi}{2}} \nu^{1/6} \pfrac{4}{e}^\nu > 1.
\end{equation}
The left-hand side of this inequality is increasing as a function of $\nu$ and the inequality is already true for $\nu=2$.
Thus $p_{k,1}(m,1) \neq 0$ for $2\leq m \leq \frac{(k-1)^2}{16\pi^2}$.
\end{proof}

\begin{proof}[Proof of Theorem~\ref{thm:not1}]
    Let $N\geq 2$ be squarefree and assume that $m$, $k$, and $N$ satisfy the inequalities of Theorem~\ref{thm:not1}.
    Then $k\geq 4$, so $\nu\geq 3$.
    
    Suppose first that $m=1$.
    Then by Proposition~\ref{prop:ineq-1}, we must verify that
    \begin{equation} \label{eq:f-nu-N-le-1}
        f(\nu,N) := \sqrt{\frac{2\pi}{\nu}} \pfrac{\nu}{\nu-1} \pfrac{2\pi e}{N\nu}^\nu < 1.
    \end{equation}
    Observe that $f(\nu,N)$ is decreasing in $N$ for fixed $\nu$, and if $2\pi e < N\nu$, then $f(\nu,N)$ is decreasing in $\nu$ for fixed $N$.
    Since $f(3,8) = .782\ldots$, the inequality \eqref{eq:f-nu-N-le-1} is satisfied for pairs $(\nu,N)$ with $\nu\geq 3$ and $N\geq 8$.
    For pairs $(\nu,N)$ with $\nu\geq 3$ and $2\leq N \leq 7$, we have $f(\nu,N) \leq f(\nu,2)$ and $f(9,2) = .586\ldots$.
    Thus it suffices to consider the cases $3\leq \nu \leq 8$ with $\nu$ odd and $2\leq N\leq 7$.
    Of these cases, the pairs $(\nu,N)$ for which $f(\nu, N)\geq 1$ and both inequalities in \eqref{eq:thm-k-m-bounds} are satisfied are $(5,3)$ and $(7,2)$.
    
    For these two edge cases, we estimate $p_{k,N}(1,1)$ directly. 
    Write $p_{k,N}(1,1)=S_1+S_2$, where 
    \[
        S_1=1+2\pi i^{\nu+1}\frac{K(1,1,N)}{N}J_\nu\left(\frac{4\pi}{N}\right)\quad\text{and}\quad S_2= 2\pi i^{\nu+1}\sum_{c\ge 2}\frac{K(1,1,cN)}{cN}J_\nu\left(\nu\frac{\delta}{c}\right).
    \] 
    In each case, $S_1 > 1$ and by \eqref{eq:Jupper2} we have $|S_2| < \frac 15$. This completes the proof when $m=1$.
    Now suppose that $m\geq 2$. Then by Proposition~\ref{prop:ineq-2} it suffices to verify that
    \begin{equation} \label{eq:thm-3-ineq-verify}
        \frac{N}{\epsilon_N} < C\sqrt{\frac{\pi}{2}} \, 3^{\frac16} \pfrac{4}{e}^{k-1}.
    \end{equation}
    By Corollary~\ref{cor:ep-N-lower} we have $\epsilon_N \geq g(N)^{-1}$, where $g(N)$ is defined in \eqref{eq:g-N-def}.
    Since 
    \[
        C \sqrt{\frac{\pi}{2}} \frac{3^{\frac 16}e}{4} > \frac 49,
    \]
    the inequality \eqref{eq:thm-3-ineq-verify} is satisfied when
    \[
        k > \frac{\log(\frac 94 Ng(N))}{\log 4 - 1}.
    \]
    This completes the proof of Theorem~\ref{thm:not1}.
\end{proof} 

\begin{proof}[Proof of Theorem~\ref{thm:Ndivm}]
    Let $N\geq 2$ be squarefree and suppose that $k\geq 4$.
    If $N\mid m$ then $m\geq 2$ and by Lemma~\ref{lem:kloo-items} we have $|K(m,1,N)| = 1$. 
    Thus, the desired inequality is again \eqref{eq:to-show-thm1}, and the remainder of the proof is the same as before.
\end{proof}

\begin{proof}[Proof of Theorem~\ref{thm4}]
    Suppose that $m$ satisfies the inequality \eqref{eq:thm4-m-ineq} and
    let $I$ denote the interval
    \[
        I=\begin{cases}
            \{1, 2, \ldots, N\} & \text{ if } m > N, \\
            \{N+1, N+2, \ldots, 2N\} & \text{ if } m\leq N.
        \end{cases}
    \]
    Then $I$ is a complete residue system modulo $N$ and $m\notin I$.
    Furthermore, for $n\in I$ we have $\frac{4\pi\sqrt{mn}}{N\nu} \leq 1$.
    To prove that $P_{k,m,N} \neq 0$, it suffices to prove that
    \begin{equation} \label{eq:mn-sum}
        \frac 1{n^{\nu/2}} \sum_{c\geq 1} \frac{K(m,n,Nc)}{Nc} J_\nu\left( \frac{4\pi \sqrt{mn}}{Nc} \right)
    \end{equation}
    is nonzero for some $n \in I$.

    For a fixed $c$, let $\bm v_c$ denote the vector indexed by $n\in I$ whose $n$-th entry is the $c$-summand in \eqref{eq:mn-sum}.
    Write $\bm v = \bm v_1 + \bm t$, where $\bm t = \sum_{c\geq 2}\bm v_c$.
    It suffices to show that $\bm v \neq \bm 0$.
    By Lemma~\ref{lem:Jlower} we have
    \begin{equation}
        \lVert \bm v_1 \rVert_2^2 \geq \frac{C^2 \delta^{2\nu}}{N^2 \nu^{2/3}} \sum_{n\in I} |K(m,n,N)|^2.
    \end{equation}
    The inner sum is the second moment appearing in Lemma~\ref{lem:kloo-second-moment}, so we have
    \begin{equation}
        \lVert \bm v_1 \rVert_2 \geq \frac{C \delta^\nu}{\nu^{1/3}} \sqrt{\frac{\varphi(N)}{N}}.
    \end{equation}
    On the other hand, by the triangle inequality for the $2$-norm, the tail satisfies
    \begin{equation}
        \lVert \bm t \rVert_2 \leq \sum_{c\geq 2} \lVert \bm v_c \rVert_2 \leq \sum_{c\geq 2} \left( \sum_{n\in I} \frac{|K(m,n,Nc)|^2}{n^\nu N^2 c^2} \left|J_{\nu}\pfrac{4\pi \sqrt{mn}}{Nc}\right|^2 \right)^{1/2},
    \end{equation}
    so by \eqref{eq:rankin-j-upper} we have
    \begin{equation}
        \lVert \bm t \rVert_2 \leq \frac{\delta^\nu}{\sqrt{2\pi\nu}} \pfrac{e}{2}^\nu \sum_{c\geq 2} \frac{1}{Nc^{\nu+1}} \left( \sum_{n\in I} |K(m,n,Nc)|^2 \right)^{1/2}.
    \end{equation}
    The elements of $I$ are distinct modulo $Nc$, so by positivity we may enlarge the sum to include a complete residue system modulo $Nc$.
    Using the second moment evaluation in Lemma~\ref{lem:kloo-second-moment} again, we obtain
    \begin{equation}
        \lVert \bm t \rVert_2 \leq \frac{\delta^\nu}{\sqrt{2\pi\nu}} \pfrac{e}{2}^\nu \sqrt{\frac{\varphi(N)}{N}} \sum_{c\geq 2} \frac{1}{c^{\nu}} \leq \frac{\sqrt{2} \, \delta^\nu}{\sqrt{\pi\nu}} \pfrac{e}{4}^\nu \sqrt{\frac{\varphi(N)}{N}}.
    \end{equation}
    To ensure that $\lVert \bm v_1 \rVert_2 > \lVert \bm t \rVert_2$, it suffices to take $\nu$ large enough so that
    \begin{equation}
        C \sqrt{\frac \pi 2} \pfrac 4e^\nu \nu^{1/6} > 1,
    \end{equation}
    and this holds for $\nu \geq 3$.
\end{proof}

{\bf AI Disclosure.} The authors used ChatGPT to assist in discovering the lower bound in Proposition \ref{prop:kloo-p-lower}, improving a previous version of Theorem \ref{thm4}, and proofreading. 
All writing was done by the authors, who take full responsibility for the contents of the manuscript.

\printbibliography

\end{document}